\documentclass[10pt]{amsart}
\usepackage{tikz-cd}
\usetikzlibrary{arrows.meta}
\usepackage{amssymb}
\usepackage{mathrsfs}
\usepackage[shortlabels]{enumitem}
\usepackage[pdfusetitle,colorlinks,linkcolor=black,citecolor=black,urlcolor=black]{hyperref}
\usepackage[color = blue!20, bordercolor = black, textsize = tiny]{todonotes}
\usepackage[capitalise]{cleveref}
\usepackage{comment}

\numberwithin{equation}{section}
\newtheorem{thm}[subsection]{Theorem}
\newtheorem{cor}[subsection]{Corollary}
\newtheorem{lem}[subsection]{Lemma}

\theoremstyle{definition}

\newcommand{\A}{\mathbb{A}}

\newcommand{\F}{\mathbb{F}}
\newcommand{\G}{\mathbb{G}}
\renewcommand{\P}{\mathbb{P}}
\newcommand{\Q}{\mathbb{Q}}

\newcommand{\Z}{\mathbb{Z}}

\newcommand{\cO}{\mathcal{O}}

\newcommand{\rH}{\mathrm{H}}

\DeclareMathOperator{\Spec}{Spec}

\DeclareMathOperator{\chara}{char}

\newcommand{\colim}{\mathop{\mathrm{colim}}}

\newcommand{\Sm}{\mathrm{Sm}}

\DeclareMathOperator{\fib}{fib}

\newcommand{\Alg}{\mathrm{Alg}}

\newcommand{\SH}{\mathrm{SH}}

\newcommand{\MS}{\mathrm{MS}}

\newcommand{\Kth}{\mathrm{K}}

\newcommand{\syn}{\mathrm{syn}}
\newcommand{\Nis}{\mathrm{Nis}}
\newcommand{\cdh}{\mathrm{cdh}}

\newcommand{\mot}{\mathrm{mot}}

\newcommand{\et}{\mathrm{\acute{e}t}}

\newcommand{\KGL}{\mathrm{KGL}}

\newcommand{\HZ}{\mathrm{H}\mathbb{Z}}
\newcommand{\HF}[1]{\mathrm{H}\F_{#1}}
\newcommand{\HQ}{\mathrm{H}\Q}
\newcommand{\LAone}{L_{\A^1}}
\newcommand{\Letale}{L_{\et}}
\newcommand{\Lcdh}{L_{\cdh}}
\newcommand{\Gm}{\G_m}
\newcommand{\Cech}{\check{C}}

\begin{document}
\title{Pullbacks of the Elmanto--Morrow motivic cohomology spectrum}
\author{Doosung Park}
\address{Department of Mathematics and Informatics, University of Wuppertal, Germany}
\email{dpark@uni-wuppertal.de}
\date{\today}

\begin{abstract}
We prove that the Elmanto--Morrow motivic cohomology spectrum in $\MS$
is compatible with pullbacks.
\end{abstract}
\maketitle

\section{Introduction}

Let $k$ be a perfect field. Elmanto and Morrow defined non-$\A^1$-invariant
motivic cohomology $\Z(d)^{\mot}(S)$ for any qcqs $k$-scheme $S$ and
integer $d\geq 0$. Since this theory satisfies the projective bundle
formula \cite[Theorem~1.1(8)]{EM}, using \cite[Construction 6.5]{AHI2},
we can construct a motivic spectrum $\HZ^{\mot}$ in the Nisnevich version of the
$\infty$-category $\MS(S)$ of Annala--Hoyois--Iwasa \cite{AHI25}.

In \cite[Section~1.6.2]{EM}, Elmanto and Morrow hoped that $\HZ^{\mot}$
in $\MS(S)$ could be constructed from $\HZ^{\mot}$ in $\MS(k)$ by a
universal procedure.
First, left Kan extend from smooth schemes to qcqs schemes, and then
impose the projective bundle formula, elementary blow-up excision, and
Nisnevich descent. Equivalently, the canonical map
\[
  g^*\HZ^{\mot}\longrightarrow\HZ^{\mot}
\]
should be an equivalence, where $g\colon S\to\Spec(k)$ is the structure
morphism. The purpose of this paper is to prove this:

\begin{thm}\label{thm:pullbacks}
Let $S$ be a qcqs $k$-scheme with structure morphism
$g\colon S\to\Spec(k)$. Then the canonical map
$g^*\HZ^{\mot}\to\HZ^{\mot}$ is an equivalence.
\end{thm}

In positive characteristic, the proof assumes resolution of
singularities over perfect fields.
Bhatt and Kollár publicly posted Lean code for a proof of the required resolution theorem, supplied by an anonymous contributor \cite{BKResolutions}.

\subsection*{Acknowledgements}
This research was conducted in the framework of the DFG-funded research training group GRK 2240: \emph{Algebro-Geometric Methods in Algebra, Arithmetic and Topology}.

\subsection*{AI disclosure}

With hints from the author, GPT 6.3-Astra proved
Theorem~\ref{thm:pullbacks}. The author fully understood the arguments and
rewrote them. AI then helped with the revision.

\section{\texorpdfstring{Tensoring $\A^1$-acyclic and \'etale acyclic objects}%
  {Tensoring A1-acyclic and etale acyclic objects}}

Throughout this section, $S$ is a qcqs scheme. We begin with a geometric lemma.

\begin{lem}\label{lem:finite-etale-refinement}
Let $Y\to X$ be a surjective finite \'etale morphism of schemes.
Nisnevich locally on $X$, it admits a refinement $V\to X$ that is
surjective finite \'etale and admits a closed immersion
$V\hookrightarrow X\times\Gm$.
\end{lem}

\begin{proof}
By passing to henselian local rings, we may assume that $X=\Spec(A)$
with $A$ henselian local. There is a finite \'etale cover
$\Spec(B)\to\Spec(A)$ with $B$ local such that $\Spec(B)$ is a connected
component of $Y$. Let $\mathfrak{m}$ and $\mathfrak{n}$ be the maximal
ideals of $A$ and $B$, respectively. By
\cite[Tag~\href{https://stacks.math.columbia.edu/tag/030N}{030N}]{stacks-project},
we have
\[
  B/\mathfrak{n}\simeq (A/\mathfrak{m})[t]/(\bar f)
\]
for some monic separable polynomial $\bar f$ with $\bar f(0)\ne 0$.
Lift $\bar f$ to a monic polynomial $f\in A[t]$ and set $C:=A[t]/(f)$.
Separability gives $\gcd(\bar f,\bar f')=1$, so $\bar f'$ is invertible
in $C/\mathfrak{m}C$. As $C$ is finite over the local ring $A$, this
implies that $f'$ is invertible in $C$. Thus $A\to C$ is \'etale by
\cite[Tag~\href{https://stacks.math.columbia.edu/tag/00UC}{00UC}]{stacks-project}.

By \cite[Tag~\href{https://stacks.math.columbia.edu/tag/04GK}{04GK}]{stacks-project},
we have $B\simeq C$ because their reductions modulo $\mathfrak{m}$ are
isomorphic. Moreover, $\bar f(0)\ne 0$ implies $f(0)\in A^\times$, so
$t$ is invertible in $C$. Hence
\[
  B\simeq A[t,t^{-1}]/(f).
\]
This yields the required closed immersion
$V=\Spec(B)\hookrightarrow\Spec(A)\times\Gm$.
\end{proof}

We often write $X_+$ for its motivic suspension spectrum $\Sigma^\infty X_+$.
The following consequence of Burghardt's result \cite[Remark~2.1.3]{Burg} is a key input in the proof
of Theorem~\ref{thm:pullbacks}.

\begin{lem}\label{lem:tensor-acyclic}
Let $E,F\in\MS(S)$ satisfy $\LAone E\simeq 0$ and $\Letale F\simeq 0$.
Then $E\otimes F\simeq 0$.
\end{lem}

\begin{proof}
Since $\LAone E\simeq 0$, $E$ belongs to the localizing tensor ideal
generated by $\A^1/0$. It suffices to show that $(\A^1/0)\otimes F\simeq 0$.
Since $\Letale F\simeq 0$, $F$ belongs to the subcategory generated under
colimits and desuspensions, including Tate desuspensions, by the cofibers of
\[
  |\Cech(Y/X)_+|\longrightarrow X_+,
\]
where $\Cech(Y/X)$ is the \v{C}ech nerve of an \'etale covering
$Y\to X$ with $X\in\Sm_S$, and $|{-}|$ denotes geometric realization.
By the smooth projection formula for $X\to S$, it suffices to show that
\[
  |\Cech(Y/X)_+|\otimes(\A^1/0)
  \longrightarrow X_+\otimes(\A^1/0)
\]
is an equivalence in $\MS(X)$.

By \cite[Lemma~3.3.26]{CD19} and Lemma~\ref{lem:finite-etale-refinement},
Nisnevich locally on $X$ there is a surjective finite \'etale
refinement $V\to X$ admitting a closed immersion $V\hookrightarrow X\times\Gm$.
The covering $Y\times_X V\to V$ has a section induced by $V\to Y$, so
the \v{C}ech augmentation becomes an equivalence after pullback to $V$.
Burghardt \cite[Remark~2.1.3]{Burg} implies that its cofiber vanishes
after tensoring with $\A^1/0$, as desired.
\end{proof}

A morphism $\alpha$ in $\MS(S)$ is called an \emph{\'etale equivalence} if $L_\et \alpha$ is an equivalence.
We use the following consequence of Lemma~\ref{lem:tensor-acyclic} in the
proof of Theorem~\ref{thm:pullbacks}.

\begin{lem}\label{lem:joint-detection}
Let $R\in\Alg(\MS(S))$. Suppose there is an \'etale equivalence
$R\to E$ with $E\in\MS(S)$ and $\LAone E\simeq 0$. If an
$R$-module $M$ satisfies $\LAone M\simeq 0\simeq\Letale M$, then
$M\simeq 0$.
\end{lem}

\begin{proof}
Since $\Letale\fib(R\to E)\simeq 0$,
Lemma~\ref{lem:tensor-acyclic} implies $\fib(R\to E)\otimes M\simeq 0$.
It also implies $E\otimes M\simeq 0$. Hence $R\otimes M\simeq 0$.
The composite $M\to R\otimes M\to M$ of the unit and the action is
the identity, so $M\simeq 0$.
\end{proof}

\section{\'Etale comparison in positive characteristic}

In this section, assume $\chara(k)=p>0$.
Let $\HF{p}^{\syn}$ and $\Lcdh\HF{p}^{\syn}$ be the motivic spectra representing
mod-$p$ syntomic cohomology and its cdh sheafification, respectively.
We write $\F_p^{\mot}(d)$ and $\F_p^{\syn}(d)$ for the corresponding
weight-$d$ motivic and syntomic complexes. Form $\mathrm{H}\mathbb{Z}^\mathbb{A}$ from the $\mathbb{A}^1$-local motivic cohomology $\Z(d)^\mathbb{A}$ due to Bachmann--Elmanto--Morrow \cite[Theorem 1.1]{BEM} using \cite[Construction 6.5]{AHI2}.
The Elmanto--Morrow square
\cite[Theorem~4.29]{EM} yields a cartesian
square
\begin{equation}\label{eq:em-square}
  \begin{tikzcd}
    \HF{p}^{\mot} \arrow[r] \arrow[d] &
      \HF{p}^{\syn} \arrow[d] \\
    \HF{p}^{\A} \arrow[r] & \Lcdh\HF{p}^{\syn},
  \end{tikzcd}
\end{equation}
since all four theories satisfy the projective bundle formula with
compatible first Chern classes \cite[Section~5]{EM}.

The purpose of this section is to show that $\HF{p}^{\mot} \to \HF{p}^{\syn}$ is an \'etale equivalence when the base scheme $S$ is a separated finite-type $k$-scheme.

\begin{lem}\label{lem:closed-etale-comparison}
Let $i\colon Z\to S$ be a closed immersion of separated
finite-type $k$-schemes with $Z$ smooth. Then the natural map
\[
  i_*\HF{p}^{\mot}
  \longrightarrow i_*\HF{p}^{\syn}
\]
is an \'etale equivalence.
\end{lem}

\begin{proof}
For every $U\in\Sm_S$ and $d\geq 0$, it suffices to show that
\[
  \bigl(\Letale i_*\F_p^{\mot}(d)\bigr)(U)
  \longrightarrow
  \bigl(\Letale i_*\F_p^{\syn}(d)\bigr)(U)
\]
is an equivalence. By Geisser--Levine \cite{GL} and
\cite[Remarks~4.18 and~4.32, Theorem~6.1, and Corollary~6.5]{EM},
on a smooth $k$-scheme $W$ the map
$\F_p^{\mot}(d)(W)\to\F_p^{\syn}(d)(W)$ is identified with the
map to the \'etale hypersheafification
\[
  R\Gamma_{\Nis}(W,\Omega^d_{\log})[-d]
  \longrightarrow R\Gamma_{\et}(W,\Omega^d_{\log})[-d].
\]
For an \'etale $V\to U$, the scheme $W:=V\times_S Z$ is smooth over $k$,
and both sides have a uniform homological upper bound,
depending on $\dim U$.
By
\cite[Lemma~6.5.2.9]{HTT}, it suffices to show that
\[
  \bigl(L_{\et}^\wedge i_*\F_p^{\mot}(d)\bigr)(U)
  \longrightarrow
  \bigl(L_{\et}^\wedge i_*\F_p^{\syn}(d)\bigr)(U)
\]
is an equivalence, where $L_{\et}^\wedge$ denotes \'etale
hypersheafification.

By \cite[Remark~6.5.2.2 and Proposition~6.5.2.14]{HTT}, we only need to check the
map on stalks
\begin{equation}\label{eq:closed-etale-stalks}
  \bigl(i_*\F_p^{\mot}(d)\bigr)_{\bar u}
  \longrightarrow \bigl(i_*\F_p^{\syn}(d)\bigr)_{\bar u}
\end{equation}
at every geometric point $\bar u$ of $U$. For $\bar u$ in $U\times_S Z$,
base change to $U\times_S Z$ gives a cofinal system of \'etale
neighborhoods as in
\cite[Tag~\href{https://stacks.math.columbia.edu/tag/04FX}{04FX}]{stacks-project}.
Outside $U\times_S Z$ we may take neighborhoods disjoint from it. Taking
the corresponding filtered colimits of spectra gives
\[
  (i_*E)_{\bar u}\simeq
  \begin{cases}
    E_{\bar u} & \text{if } \bar u\in U\times_S Z,\\
    0          & \text{if } \bar u\notin U\times_S Z
  \end{cases}
\]
for a presheaf of spectra $E$ on $\Sm_Z$ with $E(\varnothing)\simeq 0$.
For $\bar u\in U\times_S Z$,
the equivalence in \eqref{eq:closed-etale-stalks} follows from
Geisser--Levine \cite{GL}.
\end{proof}

\begin{lem}\label{lem:projective-etale-comparison}
Let $f\colon X\to S$ be a projective morphism of separated finite-type
$k$-schemes. Then the natural map
\begin{equation}\label{eq:projective-etale-comparison}
  f_*\HF{p}^{\A}
  \longrightarrow f_*\Lcdh\HF{p}^{\syn}
\end{equation}
is an \'etale equivalence.
\end{lem}

\begin{proof}
We can work Zariski locally on $S$, so we may assume that $f$ admits
a factorization
\[
  X\lhook\joinrel\xrightarrow{i} S\times\P^n\xrightarrow{r}S
\]
with $i$ a closed immersion and $r$ the projection.

First assume that $X$ is smooth. By
Lemma~\ref{lem:closed-etale-comparison} and the cartesian square
\eqref{eq:em-square}, the claim holds for $i$.
The ambidexterity equivalence
$r_*\simeq r_\sharp\Sigma^{-\Omega_r}$ of Annala--Hoyois--Iwasa
\cite[Theorem~5.9]{AHI2} proves the claim, since $r_\sharp$ preserves \'etale equivalences.

In general, fix $S$ and proceed by induction on $\dim X$. The claim
holds if $X=\varnothing$. Both sides of
\eqref{eq:projective-etale-comparison} are invariant under $X\mapsto X_\mathrm{red}$,
so we may assume $X$ is nonempty and reduced. By \cite[Theorem~I of Overview]{BKResolutions},
we have a projective birational morphism $h\colon\widetilde{X}\to X$
with $\widetilde{X}$ smooth over $k$.
Then we have an abstract blow-up square
\[
  \begin{tikzcd}
    Z\times_X\widetilde{X} \arrow[r] \arrow[d] & \widetilde{X}\arrow[d,"h"]\\
    Z\arrow[r] & X
  \end{tikzcd}
\]
with $\dim Z,\dim Z\times_X \widetilde{X}<\dim X$.
The induced morphisms from $\widetilde{X}$, $Z$, and
$Z\times_X\widetilde{X}$ to $S$ are all projective. By cdh
descent for $\HF{p}^{\A}$ and $\Lcdh\HF{p}^{\syn}$, it suffices to
show the claim for these three morphisms. The claim holds for
$\widetilde{X}\to S$ since $\widetilde{X}$ is smooth. The other
two morphisms are covered by induction.
\end{proof}

\begin{cor}
\label{cor:projective-etale-comparison}
Let $S$ be a separated finite-type $k$-scheme.
Then the natural map
\[
  \HF{p}^{\mot}
  \longrightarrow \HF{p}^{\syn}
\]
is an \'etale equivalence.
\end{cor}
\begin{proof}
The case $X=S$ in Lemma \ref{lem:projective-etale-comparison} implies the claim.
\end{proof}

\section{\texorpdfstring{Proof of Theorem~\ref{thm:pullbacks}}{Proof of the main theorem}}

\begin{proof}[Proof of Theorem~\ref{thm:pullbacks}]
\emph{$\Z/p$-coefficients.}
Assume $\chara(k)=p>0$, and first let $S$ be separated and of finite
type over $k$, with structure morphism $g\colon S\to\Spec(k)$.
Consider the commutative square
\[
  \begin{tikzcd}
    g^*\HF{p}^{\mot} \arrow[r] \arrow[d] &
      \HF{p}^{\mot} \arrow[d] \\
    g^*\HF{p}^{\syn} \arrow[r,"\simeq"] & \HF{p}^{\syn} .
  \end{tikzcd}
\]
The lower horizontal arrow is an equivalence by  \cite[Examples~6.16 and~9.21]{AHI2}.
Since $g^*$ preserves \'etale equivalences, by Corollary~\ref{cor:projective-etale-comparison},
both vertical arrows are
\'etale equivalences. Hence $g^*\HF{p}^{\mot}\to\HF{p}^{\mot}$ is an
\'etale equivalence. Its fiber $M$ is a $g^*\HF{p}^{\mot}$-module, and
$\Letale M\simeq 0$.

By
\cite[Theorem~6.1(1) and Lemma~6.6(3)]{EM},
we have
\begin{equation}\label{eq:a1-localizations}
  \LAone\HZ^{\mot}\simeq\HZ^{\A},
  \qquad \LAone\HF{p}^{\syn}\simeq 0.
\end{equation}
Applying Lemma~\ref{lem:joint-detection} to
$g^*\HF{p}^{\mot}\to\HF{p}^{\syn}$, it suffices to show that
$\LAone M\simeq 0$, i.e., that the map
\[
  \LAone g^*\HF{p}^{\mot}\longrightarrow \LAone\HF{p}^{\mot}
\]
is an equivalence. The compatibility
$L_{\A^1}g^*\simeq g^*_{\SH}L_{\A^1}$ and \eqref{eq:a1-localizations}
identify it with $g^*_{\SH}\HF{p}^{\A}\to\HF{p}^{\A}$,
where $g^*_{\SH}\colon\SH(k)\to\SH(S)$ is the pullback functor. This is an equivalence.
In fact,
we have
\begin{equation}
\label{eq:a1-localizations2}
g^*_{\SH}\mathrm{H}\Z^{\A} \xrightarrow{\simeq} \mathrm{H}\Z^{\A}
\end{equation}
by Bachmann--Elmanto--Morrow \cite[Theorem~9.3(2)]{BEM} since $\rH\Z^{\A}$ is obtained from $s^0 \KGL$ \cite[Definition 4.15]{BEM}.

\emph{Arbitrary base.}
Now let $S$ be any qcqs $k$-scheme. We can work Zariski locally on
$S$, so assume that $S$ is affine. Write $S\simeq\lim_\lambda S_\lambda$,
where the $S_\lambda$ are affine of finite type over $k$ and the
transition morphisms are affine. By continuity of $\MS$ and finitarity
of the mod-$p$ motivic complexes \cite[Theorem~4.29(4)]{EM}, we have
an equivalence
\[
  \colim_\lambda u_\lambda^*\HF{p}^{\mot}
  \xrightarrow{\simeq}\HF{p}^{\mot},
\]
where $u_\lambda\colon S\to S_\lambda$ denotes the projection.
The claim holds for each $S_\lambda$, so
\[
  \colim_\lambda u_\lambda^*\HF{p}^{\mot}
  \simeq \colim_\lambda g^*\HF{p}^{\mot}
  \simeq g^*\HF{p}^{\mot}.
\]
This proves the claim with $\Z/p$-coefficients.

\emph{$\Z/\ell$-coefficients.}
For a prime $\ell$ invertible in $k$, Burghardt \cite[Theorem~2.2.3]{Burg}
showed that every cofiber of multiplication by $\ell$ in $\MS(S)$ is
$\A^1$-local. Thus both the source and target of
$g^*\HF{\ell}^{\mot}\to\HF{\ell}^{\mot}$ are $\A^1$-local.
Combining this with \eqref{eq:a1-localizations} and \eqref{eq:a1-localizations2}
proves the claim with $\Z/\ell$-coefficients.

\emph{$\Q$-coefficients.}
By \cite[Theorems~4.13(2) and~4.33(2)]{EM}, there is a natural
multiplicative splitting
\begin{equation}\label{eq:rational-k-splitting}
  \Kth(S)_{\Q}\simeq \bigoplus_{j\geq 0}\Q(j)^{\mot}(S)[2j].
\end{equation}
The Bott class $1-[\cO(-1)]$ on the pointed $\P^1$ has only its
weight-one component $c_1(\cO(1))$. This can be checked over the prime
field and then pulled back. By multiplicativity, the splitting
identifies the Bott bonding maps with the first Chern class bonding
maps. It follows that \eqref{eq:rational-k-splitting} yields
\[
  \KGL_{\Q}\simeq
  \bigoplus_{n\in\Z}\HQ^{\mot}(n)[2n].
\]
Since $\KGL$ commutes with pullbacks,
naturality of the splitting
implies the claim with $\Q$-coefficients.

\emph{Conclusion.}
Put $N:=\fib(g^*\HZ^{\mot}\to\HZ^{\mot})$. Then $N/\ell\simeq 0$
for every prime $\ell$, so $N\simeq N_{\Q}$. Since $N_{\Q}\simeq 0$,
we conclude that $N\simeq 0$.
\end{proof}

\bibliography{bib}
\bibliographystyle{siam}

\end{document}